\documentclass{article}
\usepackage{amssymb,amsmath,amsthm, mathrsfs}
\usepackage{graphicx, float,color}
\usepackage[encapsulated]{CJK}
\usepackage[english]{babel}
\usepackage[colorlinks=true]{hyperref}
\hypersetup{urlcolor=blue, linkcolor=red, citecolor=blue}
\usepackage{geometry} % to change the page dimensions
\usepackage{array} % for better arrays (eg matrices) in maths
\usepackage{paralist} % very flexible & customisable lists (eg. enumerate/itemize, etc.)
\usepackage{verbatim} % adds environment for commenting out blocks of text & for better verbatim
\usepackage[all]{xy}
\newtheorem{theorem}{Theorem}[section]

\newtheorem {proposition}[theorem]{Proposition}
\newtheorem {corollary}[theorem]{Corollary}

\newtheorem {remark}{Remark}[section]

\usepackage{sectsty}

\title{Dynamics of weighted pseudo-shifts on non-metrizable spaces}

\author{Jun-Hyok Choe, Hyon-Hui Ju*}

\date{}
\begin{document}
\maketitle
{\makeatletter\renewcommand*\@makefnmark{}\footnotetext{

*Corresponding author E-mail address:
hh.ju0524@ryongnamsan.edu.kp(Hyon-Hui Ju) }\makeatother}
	
\centerline{Faculty of Mathematics, {\bf Kim Il Sung} University,}
	
\centerline{Pyongyang, Democratic People's Republic of Korea}
%\selectlanguage{english} %%% remove comment delimiter ('%') and select language if required
	
\begin{abstract}
We investigate several dynamical properties for weighted pseudo-shifts defined on non-metrizable spaces. We first characterize the $\mathcal F-$transitivity for shift operators where $\mathcal F$ is a Furstenberg family, which gives an answer to an open question posed by J. Bonet, T. Kalmes and A. Peris. We also prove that Devaney chaotic shift operators are frequently hypercyclic. Next, we characterize topologically mixing weighted pseudo-shifts and show that topologically recurrent weighted pseudo-shifts are weakly mixing. As an application, we give some conditions under which weighted pseudo-shifts defined on K\"{o}the co-echelon spaces are $\mathcal F-$transitive. In particular, we show that the differentiation operator on the space of germs of holomorphic functions is Devaney chaotic, frequently hypercyclic and topologically mixing.		
\end{abstract}
	

\section{Introduction}
It is now well-known that linear operators may represent a chaotic behavior. Among many definitions of chaos, a popular one is the notion proposed by Devaney in 1986 \cite{D86}. A continuous linear map $T$ on a topological vector space $X$ is said to be \emph{chaotic in the sense of Devaney} if it admits a dense set of periodic points and is topologically transitive, that is, for every pair $U, V\subset X$ of nonempty open sets there exists $n\in\mathbb N$ such that $T^n(U)\cap V\neq \emptyset$. Topological transitivity, which is a main ingredient of chaos, was strengthened to produce stronger forms of transitivity, such as topological mixing, topological ergodicity and weak mixing. The authors of $\cite{BM19}$ provided a generalized tool for investigating these notions by introducing the definition of $\mathcal F-$transitivity. Their classification of topologically transitive operators by means of Furstenberg family $\mathcal F$ has given rise to the research of $\mathcal F-$transitivity of operators in the setting of linear dynamics. In particular, \cite{AK21} generalized the results of \cite{BM95} by characterizing the $\mathcal F-$transitivity for composition operators on the space of holomorphic functions.

The famous Birkhoff transitivity theorem states that if $X$ is a separable complete metric space without isolated points, then $T$ is topologically transitive on $X$ if and only if $T$ is hypercyclic, i.e. there exists a point $x\in X$ such that its orbit $\{T^n x:n\in\mathbb N\}$ is dense in $X$. The latter, which pertains to Invariance Subspace Problem, has been one of the main issues in operator theory(\cite{BM16, L24, S10}). One stronger version of hypercyclicity is called frequent hypercyclicity and has been intensively studied by many authors, due to its close relation with Ergodic theory. For example, one may refer to \cite{BG06, BG18, BR15, M17}.

Weighted shifts provide a rich source of examples and counterexamples for operator-theorists. Moreover, many well-known operators such as a differentiation operator on the space of holomorphic functions and annihilation and creation operators on the space of rapidly decreasing functions are isomorphic to weighted shifts on some sequence spaces. This motivated researchers to study dynamics of weighted shifts defined on several sequence spaces which are Banach or Fr\'{e}chet spaces, see \cite{BR15, S95, WZ13, YY17}. Recently, J. Bonet, T. Kalmes and  A. Peris initiated the study on the dynamics of shift operators on non-metrizable sequence spaces \cite{BK20}. Specifically, they investigated topological transitivity, mixing, ergodicity and hypercyclicity for certain shifts in the setting of a general locally convex space, whose topology is induced by an increasing sequence of Fr\'{e}chet spaces(namely, an LF-space). Applying these results, they obtained characterizations of some dynamical properties for weighted shifts defined on K\"{o}the co-echelon spaces.

The present paper is mainly inspired by \cite{BK20}. In this paper, we first generalize the results in \cite{BK20} by characterizing $\mathcal F-$transitivity for shift operators on LF-spaces with stepwise Schauder basis. In particular, we give a necessary and sufficient condition for topological ergodicity, and thus settle the open question posed in \cite{BK20}. Furthermore, we characterize Devaney chaos for these operators and use this condition to show that Devaney chaotic shifts are frequently hypercyclic in our context.

In this paper we also investigate the dynamics of weighted pseudo-shifts acting on the same space. The weighted pseudo-shift was introduced by K. -G. Grosse-Erdmann as a generalization of the weighted shift in \cite{G00}. Various dynamical properties like hypercyclicity, $\mathcal F-$transitivity and chaos for weighted pseudo-shifts were discussed in many articles, for example, see \cite{JC25, LQ23, WZ17}. Weighted pseudo-shifts may represent more complex behavior than weighted shifts and therefore allow us to construct examples classifying some dynamical properties, which was not possible by "traditional" weighted shifts(see \cite{JC25}). Here we characterize topologically mixing weighted pseudo-shifts defined on non-metrizable spaces and give some conditions for its $\mathcal F-$transitivity. Furthermore, we show that topological recurrence, topological transitivity and weak mixing are all equivalent for these operators.

As an application, we apply our results to weighted pseudo-shifts on duals of power series spaces, which are isomorphic to some well-known spaces in analysis. In particular, we investigate the dynamics of the differentiation operator acting on the space of germs of holomorphic functions.

This paper is organized as follows: In Section 2, we collect some notations and prior results used throughout the paper. In Section 3 we state the main results of this paper. We first characterize the $\mathcal F-$transitivity for shift operators defined on LF-spaces with stepwise Schauder basis, which consequently solves an open problem stated in \cite{BK20}. Next we characterize Devaney chaotic shift operators in this general setting and show that chaos implies frequent hypercyclicity for these operators. We also study several dynamical properties of weighted pseudo-shifts in the same framework and give some conditions for $\mathcal F-$transitivity and topological recurrence. In Section 4, we evaluate our results for weighted pseudo-shifts defined on K\"{o}the co-echelon spaces. In Section 5, we deal with a special case where the underlying space is the dual of some power series space and show that the differentiation operator acting on the space of germs of holomorphic functions is Devaney chaotic, frequently hypercyclic and topologically mixing.

\section{Preliminaries}
\subsection{Linear dynamics and Furstenberg families}

Throughout this paper, $\mathbb Z_+$ denotes the set of non-negative integers and $\mathbb N$ means the set of natural numbers. In this subsection we recall some concepts concerning linear dynamics and Furstenberg families.

We assume that $X$ is a topological vector space and $T$ is an operator(i.e. continuous linear mapping) on $X$. $T$ is called \emph{topologically transitive} on $X$ if the \emph{return set}
\[ N(U,V)=\{ n\in\mathbb N:T^n(U)\cap V\neq\emptyset \} \]
is nonempty(or equivalently infinite) for every pair $U,V\subset X$ of nonempty open sets. In general, for an infinite set $I\subset\mathbb N$, we say $(T^n)_{n\in I}$ is topologically transitive on $X$ provided for every nonempty open sets $U, V\subset X$ there exists $n\in I$ with $n\in N(U,V)$.

In the last few decades, there have been an intensive study on some transitivity properties that are stronger than "mild" transitivity, such as weak mixing, topological ergodicity and topological mixing. $T$ is called \emph{weakly mixing} on $X$ if $T\bigoplus T$ is topologically transitive on $X\bigoplus X$, which is equivalent to demanding that $N(U,V)$ is thick(i.e. $\forall m\in\mathbb N, \exists n\in\mathbb N, \{ n,n+1,\cdots, n+m \}\subset N(U,V)$) for every nonempty open sets $U,V\subset X$. Moreover, $T$ is called \emph{topologically ergodic} on $X$ provided for every pair $U, V\subset X$ of nonempty open sets $N(U,V)$ is syndetic, that is,
\[ \exists m\in\mathbb N, \forall n\in\mathbb N, \{ n,n+1, \cdots, n+m \}\cap N(U,V)\neq \emptyset. \]
and \emph{topologically mixing} if $N(U, V)$ is cofinite.

Another important notion of linear dynamics is one of recurrence, which was originally introduced in topological dynamics by Poincar\'{e} and Birkhoff and studied in the linear space setting in \cite{BG22, BM16, CM14}. $T$ is called \emph{topologically recurrent} on $X$ if for every nonempty open set $U\subset X$, the set $N(U, U)$ is nonempty. For Banach space case, the notion of topological recurrence is equivalent to that of \emph{linear recurrence}, that is, the set of $x\in X$ such that some subsequence of $(T^n x)_{n\in\mathbb N}$ converges to $x$ is dense in $X$(see Proposition 2.1, \cite{CM14}).

Next we collect some notions concerning Furstenberg families.
Let $\mathcal P$ be the collection of all subsets of $\mathbb Z_+$. A collection $\mathcal F\subset \mathcal P$ is called a \emph{Furstenberg family} if it is hereditarily upward, that is, $F_1\subset F_2$ and $F_1\in\mathcal F$ imply $F_2\in\mathcal F$.

Given a Furstenberg family $\mathcal F$, its dual family $\mathcal F^*$ is defined by
\[ \mathcal F^*=\{ F\in\mathcal P:\mathbb Z_+\setminus F\not\in\mathcal F \}=\{ F\in\mathcal P:\forall F'\in\mathcal F, F\cap F'\neq\emptyset \}. \]
One can easily check that $\mathcal F$ is a Furstenberg family if and only if $\mathcal F^*$ is and that $(\mathcal F^*)^*=\mathcal F$.

For $F\in\mathcal P$ and $i\in\mathbb Z_+$, we set
\[ F+i=\{ j+i:j\in F \} \quad \textrm{and} \quad F-i=\{ j-i:j\in F \}\cap \mathbb Z_+. \]
A Furstenberg family $\mathcal F$ is said to be \emph{+invariant} if $F+i\in\mathcal F$ for any $F\in\mathcal F$ and $i\in\mathbb Z_+$, and \emph{-invariant} if $F-i\in\mathcal F$ for any $F\in\mathcal F$ and $i\in\mathbb Z_+$. $\mathcal F$ is called \emph{translation invariant} if $\mathcal F$ is +invariant and -invariant.

One way to gain translation invariance from a given family $\mathcal F$ is to reduce it. If we define
\[ \widetilde{\mathcal F}=\{ A\subset\mathbb Z_+:\forall i\in\mathbb Z_+,\exists B\in\mathcal F, (B+[-i,i])\cap \mathbb Z_+\subset A\}, \]
then we easily see $\widetilde{\mathcal F}\subset\mathcal F$ and $\widetilde{\mathcal F}$ is translation invariant.

Some well-known Furstenberg families are the following: the collection $\mathcal F_{\textrm{inf}}$ of all infinite sets, the collection $\mathcal F_{\textrm{cof}}$ of all cofinite sets(i.e. sets with finite complements), the collection $\mathcal F_{\textrm{t}}$ of thick sets(i.e. sets containing arbitrarily long intervals of positive integers) and the collection $\mathcal F_{\textrm{s}}$ of syndetic sets(i.e. sets whose "gaps" are all bounded). It is straightforward to check that these four collections are all Furstenberg families, and that dual relations $(\mathcal F_{\textrm{inf}})^*=\mathcal F_{\textrm{cof}}$ and $(\mathcal F_{\textrm{t}})^*=\mathcal F_{\textrm{s}}$ hold.

In \cite{BM19} the authors introduced a notion of $\mathcal F-$transitivity, which covers several aforementioned transitivity properties. $T$ is called $\mathcal F-$\emph{transitive} on $X$ if $N(U,V)\in\mathcal F$ for every nonempty open sets $U,V\subset X$. From this definition we see that $\mathcal F_{\textrm{inf}}-$transitive operators are exactly those which are topologically transitive, while $\mathcal F_{\textrm{t}}-$transitivity coincides with weak mixing, $\mathcal F_{\textrm{s}}-$transitivity with topological ergodicity and $\mathcal F_{\textrm{cof}}-$transitivity with topological mixing.

$T$ is called \emph{frequently hypercyclic} if there is some $x\in X$ such that, for any nonempty open subset $U$ of $X$, the set $\{n\in\mathbb N;T^n x\in U\}$ has positive lower density, that is,
\[\liminf_{N\rightarrow \infty}\frac{\textrm{card}\{ 1\leq n\leq N;T^n x\in U \}}{N}>0.\]
In this case, $x$ is called a \emph{frequently hypercyclic vector} for $T$.

For more details regarding linear dynamics and Furstenberg families, one may refer to monographs \cite{BM09}, \cite{F81} and \cite{GP11}.

\subsection{LF-spaces with stepwise Schauder basis and weighted pseudo-shifts defined thereon}

Here we state the notion of an LF-space with stepwise Schauder basis introduced in \cite{BK20}, and weighted pseudo-shifts defined on this space, which will be our focus of attention in this paper.

An \emph{inductive spectrum} of Fr\'{e}chet spaces $(E_m)_{m\in\mathbb N}$ is an increasing sequence of Fr\'{e}chet spaces such that the inclusion $E_m\subset E_{m+1}$ is continuous for every $m\in\mathbb N$. The \emph{inductive limit} $E=\textrm{ind}_m E_m$ of the spectrum is the union of the sequence $(E_m)_{m\in\mathbb N}$ endowed with the finest locally convex topology such that the inclusion $E_m\subset E$ is continuous for each $m\in\mathbb N$. The space $\mathcal D(\Omega)$ of test functions, which appear in the definition of Schwartz distributions, is one of the most typical and sigfinicant examples of LF-spaces.

\textbf{(Definition 2.1)} \cite{BK20} Let $(E_m)_{m\in\mathbb N}$ be an inductive spectrum of Fr\'{e}chet spaces with inductive limit $E=\textrm{ind}_m E_m$. A sequence $(e_j)_{j\in\mathbb N}\subset E_1$ is called a \emph{stepwise Schauder basis} if $(e_j)_{j\in\mathbb N}$ is a Schauder basis for every $E_m$.

Once the stepwise Schauder basis $(e_j)_{j\in\mathbb N}$ is given, we can naturally define a weighted pseudo-shift associated with $(e_j)_{j\in\mathbb N}$ as follows.

\textbf{(Definition 2.2)} Let $E=\textrm{ind}_m E_m$ be an LF-space with stepwise Schauder basis $(e_j)_{j\in\mathbb N}$, $\phi:\mathbb N\rightarrow \mathbb N$ be a strictly increasing function with $\phi(1)>1$ and $(w_j)_{j\in\mathbb N}$ be a sequence of positive real numbers. The \emph{weighted pseudo-shift associated with} $(e_j)_{j\in\mathbb N}$ is defined by
\[ B_{w,\phi}\Big(\sum_{j=1}^\infty x_j e_j\Big)=\sum_{j=1}^\infty w_{\phi(j) }x_{\phi(j)}e_j. \]

In particular for the case where $\phi(j)=j+1$, $B_{w,\phi}$ is called a \emph{weighted backward shift} and denoted by $B_w$. Furthermore, if $w_j=1$ for every $j\in\mathbb N$, then we obtain a \emph{backward shift} $B$.

For some properties and applications of LF-spaces and related notions, one may refer to the monograph \cite{MV97}.

\section{Weighted pseudo-shifts on LF-spaces with stepwise Schauder basis}
\subsection{$\mathcal F-$transitivity and chaos for shift operators defined on LF-spaces with stepwise Schauder basis}

We investigate the $\mathcal F-$transitivity and Devaney chaos for shift operators defined on an LF-space with stepwise Schauder basis. In \cite{BK20}, the authors studied topological transitivity and mixing in the same context and gave complete characterizations of these properties. They also gave a sufficient condition for topological ergodicity, which is shown to be not necessary by giving an example. They posed an open question whether one can characterize topological ergodicity for shift operators defined on LF-space. Since $\mathcal F_\textrm{s}-$transitivity is equivalent to topological ergodicity, we give an answer to this question by characterizing $\mathcal F-$transitivity for these operators.

In order to give a condition under which a shift operator is $\mathcal F-$transitive, we need the following proposition that states the relation between $\mathcal F-$transitivity and the transitivity of $(T^n)_{n\in I}$ along specific $I\subset \mathbb N$.
\begin{proposition}
	Let $T$ be a continuous map on a topological space $X$ and $\mathcal F$ be a Furstenberg family. Then the following assertions are equivalent:\\
	(i) $T$ is $\mathcal F-$transitive on $X$;  \\
	(ii) $(T^n)_{n\in I}$ is topologically transitive on $X$ for every $I\in \mathcal F^*$.
\end{proposition}

\begin{proof}
	Let us first show (i)$\Rightarrow$(ii). Assume that there exists $I\in \mathcal F^*$ such that $(T^n)_{n\in I}$ is not topologically transitive on $X$. Then there exist nonempty open sets $U$ and $V$ in $X$ such that $N(U, V)\cap I=\emptyset$. On the other hand, since $T$ is $\mathcal F$-transitive we have $N(U,V)\in \mathcal F$, which in turn implies $N(U, V)\cap I\neq \emptyset$ by the definition of the dual family. This is a desired contradiction, so we have (i)$\Rightarrow$(ii).
	
	In order to prove (ii)$\Rightarrow$(i), let $U$ and $V$ be nonempty open subsets of $X$. By hypothesis, for every set $I\in \mathcal F^*$, there exists $n\in I$ such that $n\in N(U, V)$. Since $N(U, V)$ intersects with every set in $\mathcal F^*$, we obtain $N(U,V)\in (\mathcal F^*)^*=\mathcal F$. Hence $T$ is $\mathcal F$-transitive on $X$.
\end{proof}

By combining the above proposition and Proposition 2.4 \cite{BK20}, we obtain the following result that characterizes the $\mathcal F-$transitivity for $B$.
\begin{theorem}
	Let $\mathcal F$ be a Furstenberg family and $E$ be an LF-space with stepwise Schauder basis $(e_j)_{j\in\mathbb N}$ and associated backward shift $B$. The following assertions are equivalent:  \\
	$(i)$ $B$ is $\mathcal F-$transitive on $E$; \\
	$(ii)$ $B$ is $\widetilde{\mathcal F}-$transitive on $E$; \\
	$(iii)$ For every set $I\in \mathcal F^*$ and every $s\in \mathbb Z_+$ there exist $m\in\mathbb N$ and a strictly increasing sequence $(j_k)_{k\in\mathbb N}\subset I$ such that $\lim_{k\rightarrow\infty}e_{s+j_k}=0$ in $E_m$. \\
	
	Furthermore, if $\mathcal F^*$ is translation invariant, then condition $(iii)$ can be simplified as follows: \\
	$(iii)'$ For every set $I\in \mathcal F^*$, there exist $m\in\mathbb N$ and a strictly increasing sequence $(j_k)_{k\in\mathbb N}\subset I$ such that $\lim_{k\rightarrow\infty}e_{j_k}=0$ in $E_m$.
\end{theorem}
\begin{proof}
	(ii)$\Rightarrow$(i) is clear. If $B$ is $\mathcal F-$transitive, then $B$ is topologically transitive. Since span$\{e_j:j\in\mathbb N\}$ is dense in every $E_m$, it is also dense in $E$, which implies $B$ has a dense generalized kernel. By Corollary 12.27 \cite{GP11}, $B$ is weakly mixing on $E$. We deduce that $B$ is $\widetilde{\mathcal F}-$transitive by Lemma 2.3 \cite{BM19}, which shows (i)$\Rightarrow$(ii).
	
	We obtain (i)$\Leftrightarrow$(iii) by Proposition 3.1 and Proposition 2.4 \cite{BK20}. Since (iii)$\Rightarrow$(iii)$'$  is trivial, it suffices to show that (iii)$'\Rightarrow$(iii) holds under additional assumption on $\mathcal F$. Let $I\in\mathcal F^*$ and $s\in \mathbb Z_+$ be arbitrary. By translation invariance of $\mathcal F^*$, we have $I+s\in\mathcal F^*$ so we can find $m\in\mathbb N$ and a strictly increasing sequence $(i_k)_{k\in\mathbb N}\subset I+s$ such that $\lim_{k\rightarrow\infty}e_{i_k}=0$ in $E_m$. If we set $j_k:=i_k-s$, then we have $(j_k)_{k\in\mathbb N}\subset I$ and $\lim_{k\rightarrow\infty}e_{s+j_k}=0$ in $E_m$, which is to be shown.
\end{proof}

\begin{remark}
	If we let $\mathcal F=\mathcal F_{\textrm{inf}}$ and $\mathcal F=\mathcal F_{\textrm{cof}}$, then Theorem 3.2 coincides with Corollary 2.5 \cite{BK20}.
\end{remark}
Now by setting $\mathcal F=\mathcal F_{\textrm{s}}$ in the preceding theorem, we obtain a necessary and sufficient condition for topological ergodicity of $B$. It settles the open question posed in \cite{BK20}.

\begin{corollary}
	Let $E$ be an $LF-$space with stepwise Schauder basis $(e_j)_{j\in\mathbb N}$ and associated backward shift $B$. The following assertions are equivalent: \\
	(i) $B$ is topologically ergodic on $E$; \\
	(ii) For every thick set $I\subset \mathbb N$, there exist $m\in \mathbb N$ and a strictly increasing sequence $(j_k)_{k\in\mathbb N}\subset I$ such that $\lim_{k\rightarrow\infty}e_{j_k}=0$ in $E_m$.
\end{corollary}

Recall that the sequence $(x_n)_{n\in\mathbb N}$ in a topological space $X$ \emph{$\mathcal F-$converges to $x\in X$} if for every neighborhood $U$ of $x$, the set $\{n\in\mathbb N:x_n\in U\}$ belongs to $\mathcal F$.
We can give one sufficient condition for $\mathcal F-$transitivity by using the notion of $\mathcal F-$convergence.

\begin{proposition}
	Let $\mathcal F$ be a Furstenberg family such that $\mathcal F^*$ is translation invariant and $E$ be an LF-space with stepwise Schauder basis $(e_j)_{j\in\mathbb N}$ and associated backward shift $B$. If there exists $m\in\mathbb N$ such that $\mathcal F-\lim_j e_j=0$ in $E_m$, then $B$ is $\mathcal F-$transitive on $E$.
\end{proposition}
\begin{proof}
	We show that condition (iii)$'$ in Theorem 3.2 is satisfied under the stated hypothesis. To this end, we fix $I\in\mathcal F^*$. Since $\mathcal F-\lim_j e_j=0$ for some $m\in\mathbb N$, we have $\{j:\| e_j \|<\frac{1}{k} \}\in\mathcal F$ for every $k\in\mathbb N$, where $\|\cdot\|$ denotes the F-norm on $E_m$. So there exists $j_k\in I$ such that $\|e_{j_k}\|<\frac{1}{k}$. This implies $(j_k)_{k\in\mathbb N}\subset I$ and $\lim_{k\rightarrow \infty}e_{j_k}=0$ in $E_m$.
\end{proof}

\begin{remark}
	If we put $\mathcal F=\mathcal F_{\textrm{s}}$ in the above proposition, we obtain Proposition 2.9 \cite{BK20}, which states a (strictly) sufficient condition for topological ergodicity of $B$.
\end{remark}

Now we come to the characterization of Devaney chaos for a shift operator $B$. It is well-known that the existence of a non-trivial periodic point is equivalent to Devaney chaos for weighted shifts on Fr\'{e}chet sequence spaces(Theorem 4.8 \cite{GP11}). Here we show that an analogous claim is still valid for shift operators in the non-metrizable setting, although the characterization of topological transitivity differs from the metrizable case. To this end, we further demand the stepwise Schauder basis $(e_j)_{j\in\mathbb N}$ to be \emph{unconditional}, that is, for any $x=\sum_{j\in\mathbb N}x_j e_j\in E$ and any 0-1-sequence $(\epsilon_j)_{j\in\mathbb N}$ the series
\[ \sum_{j\in\mathbb N}\epsilon_j x_j e_j \]
converges in $X$. Under this assumption, the following theorem characterizes Devaney chaos for $B$.
\begin{theorem}
	Let $E$ be an LF-space with an unconditional stepwise Schauder basis $(e_j)_{j\in\mathbb N}$ and associated backward shift $B$. The following assertions are equivalent: \\
	(i) $B$ admits a nontrivial periodic point; \\
	(ii) There exists $m\in\mathbb N$ such that $\sum_{j\in\mathbb N}e_j\in E_m$; \\
	(iii) $B$ is Devaney chaotic on $E$.
\end{theorem}

\begin{proof}
	(i)$\Rightarrow$(ii) Let $x\neq 0$ be a nontrivial periodic point and $x\in E_m$. If we denote the period of $x$ by $N$, then we have $x_{l+kN}=x_l$ for every $l\leq N$ and $k\in\mathbb N$. Now for fixed $l\in\mathbb N$, we set
	\[
	\epsilon_j=\left\{
	\begin{array}{ll}
	1, & j=l+kN   \\
	0, & \textrm{otherwise}
	\end{array}
	\right.(k\in \mathbb Z_+).
	\]
	By unconditionality of $(e_j)_{j\in \mathbb N}$ we obtain
	\[
	\sum_{j\in\mathbb N}\epsilon_j x_j e_j=\sum_{k=0}^{\infty}x_{l+kN}e_{l+kN}=x_l \sum_{k=0}^\infty e_{l+kN}\in E.
	\]
	Since $\sum_{k=0}^\infty e_{l+kN}$ belongs to $E$ for every $l\leq N$ we deduce $\sum_{j\in\mathbb N}e_j\in E$, which yields $\sum_{j\in\mathbb N}e_j\in E_m$ for some $m\in\mathbb N$.
	
	(ii)$\Rightarrow$(iii) If $\sum_{j\in\mathbb N}e_j\in E_m$, then we have $\lim_{j\rightarrow \infty}e_j=0$ in $E_m$ and thus $B$ is topologically mixing on $E$. Now it remains to show that the set of periodic points $S$ is dense in $E$. Since $E_m$ is dense in $E$ it suffices to show that $S$ is dense in $E_m$. Again as $\overline{\textrm{span}\{ e_j:j\in\mathbb N \}}=E_m$ and $S$ is a linear subspace of $E$, we only have to show that there exists a periodic point in every neighborhood of $e_j$ in $E_m$. Let $j\in\mathbb N$ and $\epsilon>0$ be arbitrary. Then since $\sum_{i\in\mathbb N}e_i\in E_m$ and $(e_i)_{i\in\mathbb N}$ is an unconditional basis, there exists $N>j$ such that $\| \sum_{k=1}^{\infty}e_{j+kN} \|<\epsilon$ where $\|\cdot\|$ denotes the F-norm of $E_m$. Clearly we have $\| \sum_{k=0}^\infty e_{j+kN}-e_j \|<\epsilon$ and $\sum_{k=0}^\infty e_{j+kN}$ is a periodic point with period $N$.
	
	(iii)$\Rightarrow$(i) is trivial.
\end{proof}

F. Bayart and I. Ruzsa \cite{BR15} proved that the weighted shift on $l^p$ is frequently hypercyclic if and only if it is Devaney chaotic. In the sequel we show that the frequent hypercyclicity is implied by Devaney chaos for shift operators on LF-spaces with stepwise Schauder basis. In order to show this, we first give the following sufficient condition for frequent hypercyclicity of operators defined on a general topological vector space. One can compare Proposition 3.6 with the Hypercyclicity Criterion on non-metrizable space stated in \cite{P18}, and also with the Frequent Hypercyclicity Criterion in the Fr\'{e}chet space case(\cite{GP11}, Theorem 9.9).
\begin{proposition} Let $X$ be a sequentially separable topological vector space and  $T$ be a continuous linear map on $X$ such that there exist a sequentially dense subset $X_{0}:=\{x_{n}; n\in\mathbb{N}\}$ in $X$, a subspace $Y\subset X$ with finer topology $\tau$ such that $(Y,\tau)$ is an $F$-space and a map $S:X_{0}\rightarrow Y$ satisfying the following conditions:
	
	(i) $\forall x\in X_0$, $\sum^{\infty}_{n=0}T^{n}x$ converges unconditionally in $Y$;
	
	(ii) $\forall x\in X_0$, $\sum^{\infty}_{n=0}S^{n}x$ converges unconditionally in $Y$;
	
	(iii) $\forall x\in X_0$, $TSx=x$.\\
	Then $T$ is frequently hypercyclic on $X$.
\end{proposition}
\begin{proof}
	Using the F-norm in $(Y, \tau)$ the conclusion easily follows by adopting similar arguments in Theorem 9.9 \cite{GP11}.
\end{proof}
\begin{proposition}
	Let $E$ be an LF-space with an unconditional stepwise Schauder basis $(e_j)_{j\in\mathbb N}$ and associated backward shift $B$. If  $B$ is Devaney chaotic on $E$, then $B$ is frequently hypercylic.
\end{proposition}

\begin{proof}
	Let us show that the three conditions in Proposition 3.6 are all satisfied. We set $X_{0}=\textrm{span}\{e_{j};j\in\mathbb{N}\}$, which is a sequentially dense subset of $E$. Since $B$ is Devaney chaotic on $E$, there is $m\in \mathbb N$ such that $\sum_{j\in\mathbb N}e_j\in E_m$. If we put $(Y,\tau)=(E_{m}, \|\cdot\|_m)$ and
	\[S:X_0\rightarrow E_m; \sum^{s}_{j=1}x_{j}e_{j}\mapsto\sum^{s}_{j=1}x_{j}e_{j+1},\]
	then condition (i) is clearly satisfied as any finite series converges unconditionally. One easily sees that (iii) holds. In order to show that (ii) holds, by linearity, it suffices to verify that $\sum^{\infty}_{n=0}S^{n}e_{k}$ converges unconditionally in $E_{m}$ for every $k\in\mathbb{N}$, which is implied by Theorem 3.5. This concludes the proof.	
\end{proof}

\subsection{$\mathcal F-$transitivity for weighted pseudo-shifts on LF-spaces with stepwise Schauder basis}

Now we come to the $\mathcal F-$transitivity for weighted pseudo-shifts on LF-spaces. As already mentioned in Section 2, we assume that $w=(w_j)_{j\in\mathbb N}$ is a sequence of positive numbers and $\phi:\mathbb N\rightarrow \mathbb N$ is a strictly increasing function with $\phi(1)>1$. Through simple calculations, one can easily check
\[ B_{w,\phi}^n\Big(\sum_{j\in\mathbb N}x_j e_j\Big) =\sum_{j\in \mathbb N}\Big(\prod_{l=1}^{n}w_{\phi^l(j)}\Big)x_{\phi^n(j)}e_j\]
for every $n\in\mathbb N$.

We give a characterization of topological mixing for $B_{w,\phi}$.
\begin{theorem}
	Let $E$ be an LF-space with stepwise Schauder basis $(e_j)_{j\in\mathbb N}$, $\phi:\mathbb N\rightarrow \mathbb N$ be a strictly increasing function with $\phi(1)>1$ and $w=(w_j)_{j\in\mathbb N}$ be a sequence of positive numbers such that $B_{w,\phi}$ is bounded on $E$. The following assertions are equivalent: \\
	(i) $B_{w,\phi}$ is topologically mixing on $E$; \\
	(ii) For every infinite set $I\subset\mathbb N$ and $s\in\mathbb N$ there exist $m\in\mathbb N$ and a strictly increasing sequence $(j_k)_{k\in\mathbb N}\subset I$ such that
	\[ \lim_{k\rightarrow\infty}\Big(\prod_{l=1}^{j_k}w_{\phi^l(s)}\Big)^{-1}e_{\phi^{j_k}(s)}=0 \]
	in $E_m$.
\end{theorem}

\begin{proof}
	(i)$\Rightarrow$(ii) This part of the proof proceeds in essentially the same way as in Proposition 2.4 \cite{BK20}. Let us suppose that $B_{w,\phi}$ is topologically mixing on $E$ but condition (ii) is not satisfied, that is,
	
	\[
	\exists I\subset \mathbb N \textrm{(infinite)}, \exists s\in\mathbb N, \forall m\in\mathbb N, \exists U_m\subset E_m\textrm{(absolutely convex 0-neighborhood),}
	\]
	\[ \Big\{ \Big( \prod_{l=1}^{j}w_{\phi^l(s)} \Big)^{-1}e_{\phi^j(s)}:j\in I \Big\}\cap U_m \textrm{ is a finite set.} \]
	By scaling $U_m$ if needed, we can assume that $U_m$ and $\{ ( \prod_{l=1}^{j}w_{\phi^l(s)} )^{-1}e_{\phi^j(s)}:j\in I \}$ are disjoint for every $m\in\mathbb N$. On the other hand, by Proposition 2.3 \cite{BK20}, we can find a continuous seminorm $(p^{(m)})$ on $E_m$ satisfying
	\[ x=\sum_{j\in\mathbb N} x_j e_j\in E_m, r\in\mathbb N : p^{(m)}(\sum_{j=1}^r x_j e_j)\leq p^{(m)}(x) \]
	and
	\[ \{ x\in E_m: p^{(m)}(x)\leq 1 \}\subset U_m, \]
	from which we obtain $p^{(m)}(e_{\phi^j(s)})>\prod_{l=1}^j w_{\phi^l(s)}$ for every $j\in I$ and $m\in\mathbb N$. Now we observe
	\[ W=\bigcup_{k\in\mathbb N} \Big( \sum_{m=1}^k \frac{1}{2^m} \{ x\in E_m: p^{(m)}(x)\leq 1 \} \Big)\cap \Big\{ x\in E:|x_s|<\frac{1}{2} \Big\}, \]
	which is a 0-neighborhood of $E$. Since $B_{w,\phi}$ is topologically mixing on $E$ we can find $N\in\mathbb N$ such that $B_{w,\phi}^n(W)\cap (3e_s+W)\neq\emptyset$ for every $n>N$. Now if we fix $j\in I\setminus [0,N]$, then there exists $x\in W$ with $B_{w,\phi}^j x-3e_s\in W$. In particular, one can see
	\[ |(B_{w,\phi}^j x-3e_s)_s|<\frac{1}{2}\Rightarrow \Big|\prod_{l=1}^{j}w_{\phi^l(s)}x_{\phi^j(s)}-3\Big|<\frac{1}{2}\Rightarrow \Big|\prod_{l=1}^{j}w_{\phi^l(s)}x_{\phi^j(s)}\Big|>\frac{5}{2}. \]
	Moreover, by construction of $W$ there are $k\in\mathbb N$ and $y^{(m)}\in \{ y\in E_m:p^{(m)}(y)\leq 1 \}(1\leq m\leq k)$ such that $x=\sum_{m=1}^k \frac{1}{2^m}y^{(m)}$. Therefore we obtain
	\begin{eqnarray}
		\frac{5}{2}<\Big| \prod_{l=1}^{j}w_{\phi^l(s)}x_{\phi^j(s)} \Big| & \leq & \sum_{m=1}^k \frac{1}{2^m}\Big| \prod_{l=1}^{j}w_{\phi^l(s)}y_{\phi^j(s)}^{(m)} \Big|<\sum_{m=1}^k \frac{1}{2^m} |p^{(m)}(e_{\phi^j(s)})y_{\phi^j(s)}^{(m)}|= \nonumber \\
		& = & \sum_{m=1}^k \frac{1}{2^m}\bigg( p^{(m)}\Big( \sum_{l=1}^{\phi^j(s)}y_l^{(m)}e_l-\sum_{l=1}^{\phi^j(s)-1}y_l^{(m)}e_l \Big) \bigg) \nonumber \\
		& \leq & \sum_{m=1}^k \frac{1}{2^{m-1}}p^{(m)}(y^{(m)})<2, \nonumber
	\end{eqnarray}
	which is a contradiction. This proves (i)$\Rightarrow$(ii).
	
	In order to show that (ii)$\Rightarrow$(i) holds, we assume that $B_{w,\phi}$ is not topologically mixing on $E$. Then there exist nonempty open sets $U, V\subset E$ and an infinite set $A_0\subset \mathbb N$ such that $A_0\cap N(U,V)=\emptyset$. As span$\{ e_j:j\in\mathbb N \}$ is dense in $E$ we can find $r\in\mathbb N$, $x=\sum_{j=1}^r x_j e_j\in U$, $y=\sum_{j=1}^r y_j e_j\in V$ and a zero neighborhood $W$ of $E$ such that $x+W\subset U$ and $y+W\subset V$. For $A_0\subset \mathbb N$ and $s=1$, by hypothesis, there are $m_1\in\mathbb N$ and an infinite set $A_1\subset A_0$ such that $\lim_{A_1\ni j\rightarrow \infty}( \prod_{l=1}^{j}w_{\phi^l(1)})^{-1}e_{\phi^j(1)}=0$ in $E_{m_1}$. Inductively for $A_{k-1}\subset \mathbb N$ we find $m_k>m_{k-1}$ and an infinite subset $A_k\subset A_{k-1}$ such that $\lim_{A_k\ni j\rightarrow \infty}(\prod_{l=1}^{j}w_{\phi^l(k)})^{-1}e_{\phi^j(k)}=0$ in $E_{m_k}$. Now if we put $A=A_r$ and $m=m_r$, then one can easily check
	\[ \lim_{A\ni j\rightarrow \infty}\Big( \prod_{l=1}^{j}w_{\phi^l(s)} \Big)^{-1}e_{\phi^j(s)}=0 \]
	in $E_m$ for every $1\leq s \leq r$. Thus there exists $N_s\in\mathbb N$ such that $( \prod_{l=1}^{j}w_{\phi^l(s)})^{-1}e_{\phi^j(s)}\in \frac{1}{1+\sum_{l=1}^r|y_l|}W$ for every $j\in A\setminus[0,N_s]$. Setting
	\[ N=\textrm{max}\{ r, N_1, \cdots, N_r \}, \quad z_j=\sum_{s=1}^r\Big(\prod_{l=1}^{j}w_{\phi^l(s)}\Big)^{-1}y_s e_{\phi^j(s)}\]
	yields $z_j\in W$ and
	\[ B_{w,\phi}^j(x+z_j)=B_{w,\phi}^j z_j=\sum_{s=1}^r \Big( \prod_{l=1}^{j}w_{\phi^l(s)} \Big)^{-1}y_s B_{w,\phi}^j(e_{\phi^j(s)})=\sum_{s=1}^r y_s e_s=y \]
	for every $j\in A\setminus[0,N]$, which imply $j\in N(U,V)$. This is a desired contradiction.
\end{proof}

\begin{remark}
	Setting $\phi(j)=j+1$, Proposition 3.6 coincides with Corollary 2.5 b) \cite{BK20}.
\end{remark}

It is obvious from the definition that topological recurrence is weaker than topological transitivity. However, here we show that in some special case, this notion is even equivalent with weak mixing property. In fact, this assertion is valid for all the operators which admit a dense set of vectors whose orbit converges to 0.
\begin{proposition}
	Let $X$ be a topological vector space and $T$ be a continuous linear map on $X$ such that the set $X_0=\{ x\in X:\lim_{n\rightarrow \infty} T^n x=0 \}$ is dense in $X$. The following assertions are equivalent:
	
	(i) $T$ is weakly mixing on $X$;
	
	(ii) $T$ is topologically transitive on $X$;
	
	(iii) $T$ is topologically recurrent on $X$.
\end{proposition}

\begin{proof}
	(i)$\Rightarrow$(ii)$\Rightarrow$(iii) is trivial. Since every vector in $X_0$ has a bounded orbit, we have (ii)$\Rightarrow$(i) by Proposition 12.27 \cite{GP11}. In order to show that (iii)$\Rightarrow$(ii) is valid, we fix a pair $U, V\subset X$ of nonempty open sets. By assumption we can find $x, y\in X_0$ and open 0-neighborhood $W\subset X$ such that $x+W \subset U$ and $y+3W\subset  V$. Now let $N\in \mathbb N$ such that $T^n x\in W$ and $T^n y\in -W$ for every $n>N$. Since $T$ is topologically recurrent on $X$, the return set $N(y+W, y+W)$ is infinite, and we can find $z\in W$ and $j>N$ with $T^j(y+z)\in y+W$, which in turn yields $T^j z\in -T^j y+y+W\subset y+2W$. Therefore we have
	\[ T^j(x+z)=T^j x+T^j z\in W+(y+2W)= y+3W\subset V. \]
	This implies $j\in N(U,V)$, from which we conclude the proof.
\end{proof}

\begin{remark}
	From the above proposition we conclude that topological recurrence, topological transitivity and weak mixing all coincide for our weighted pseudo-shift $B_{w, \phi}$.
\end{remark}
Now for a general Furstenberg family $\mathcal F$, we give some conditions for weighted pseudo-shifts to be $\mathcal F-$transitive. Proposition 3.10 provides a necessary condition, whereas Proposition 3.11 gives a sufficient condition.
\begin{proposition}
	Let $E$ be an LF-space with stepwise Schauder basis $(e_j)_{j\in\mathbb N}$, $\phi:\mathbb N\rightarrow \mathbb N$ be a strictly increasing function with $\phi(1)>1$, $w=(w_j)_{j\in\mathbb N}$ be a sequence of positive numbers such that $B_{w,\phi}$ is bounded on $E$ and $\mathcal F$ be a Furstenberg family. If $B_{w,\phi}$ is $\mathcal F-$transitive on $E$, then we have the following: \\
	For every set $I\in\mathcal F^*$ and $s\in\mathbb N$ there exist $m\in\mathbb N$ and a strictly increasing sequence $(j_k)_{k\in\mathbb N}\subset I$ such that
	\[ \lim_{k\rightarrow\infty}\Big(\prod_{l=1}^{j_k}w_{\phi^l(s)}\Big)^{-1}e_{\phi^{j_k}(s)}=0 \]
	in $E_m$.
\end{proposition}
\begin{proof}
	By Proposition 3.1, $(B_{w, \phi}^n)_{n\in I}$ is topologically transitive for every $I\in\mathcal F^*$. Now the proof proceeds in the same fashion as in the proof of (i)$\Rightarrow$(ii) in Theorem 3.8.
\end{proof}

\begin{proposition}
	Let $E$ be an LF-space with stepwise Schauder basis $(e_j)_{j\in\mathbb N}$, $\phi:\mathbb N\rightarrow \mathbb N$ be a strictly increasing function with $\phi(1)>1$, $w=(w_j)_{j\in\mathbb N}$ be a sequence of positive numbers such that $B_{w,\phi}$ is bounded on $E$ and $\mathcal F$ be a Furstenberg family. If for every set $I\in\mathcal F^*$ and $s\in\mathbb N$ there exist $m\in\mathbb N$ and a strictly increasing sequence $(j_k)_{k\in\mathbb N}\subset I$ such that
	\[ \lim_{k\rightarrow\infty}\Big(\prod_{l=1}^{j_k}w_{\phi^l(r)}\Big)^{-1}e_{\phi^{j_k}(r)}=0 \]
	in $E_m$ for every $1\leq r\leq s$, then $B_{w,\phi}$ is $\mathcal F-$transitive on $E$.
\end{proposition}
\begin{proof}
	From the hypothesis one can adopt the arguments of the proof (ii)$\Rightarrow$(i) in Theorem 3.8 to deduce that $(B_{w,\phi}^n)_{n\in I}$ is topologically transitive for every $I\in\mathcal F^*$. We note that one does not need to construct the sequence of sets $(A_k)_k$ since the fact $\lim_{k\rightarrow \infty}(\prod_{l=1}^{j_k}w_{\phi^l(r)})^{-1}e_{\phi^{j_k}(r)}=0$ holds for every $1\leq r\leq s$. Now the conclusion follows by Proposition 3.1.
\end{proof}

\section{Strong transitivity for weighted pseudo-shifts on K\"{o}the co-echelon spaces}

Let $1\leq p<\infty$ and $V=(v^{(m)})_{m\in\mathbb N}$ be a decreasing sequence of strictly positive weights on $\mathbb N$, that is, for every $m\in\mathbb N$, $v^{(m)}=(v^{(m)}_j)_{j\in\mathbb N}$ is a sequence of positive numbers and the condition $v^{(m)}_j\geq v^{(m+1)}_j$ is satisfied for any $m,j\in\mathbb N$. In other words, $V$ is an infinite matrix whose elements are all positive and all the columns are decreasing sequences. For every row $v^{(m)}$ of $V$, we define
\[ l_p(v^{(m)}):=\{ x=(x_j)_{j\in\mathbb N}\in\mathbb K^{\mathbb N}: (x_j v_j^{(m)})_{j\in\mathbb N}\in l_p \}, \]
which becomes a Banach space by the norm $\| x \|_{l_p( v^{(m)})}:=\| (x_j v_j^{(m)})_{j\in\mathbb N} \|_{l_p}$. Since $(v^{(m)})_{m\in\mathbb N}$ is decreasing, $(l_p(v^{(m)}))_{m\in\mathbb N}$ is an inductive spectrum, so we can define its inductive limit $k_p(V)$. In analogy we can define $k_0(V)$, which is an inductive limit of $(c_0(v^{(m)}))_{m\in\mathbb N}$.

Since $k_p(V)(p\in \{0\}\cup [1,\infty))$ is an LF-space(more precisely, LB-space, that is, the inductive limit of Banach spaces) with stepwise Schauder basis $(e_j)_{j\in\mathbb N}=((\delta_{ij})_{i\in\mathbb N})_{j\in\mathbb N}$, it comes into the framework of our concern in Section 3.

Before studying dynamical properties of weighted pseudo-shifts defined on K\"{o}the co-echelon spaces, we first give a necessary and sufficient condition for $B_{w,\phi}$ to be bounded on $k_p(V)$.

\begin{theorem}
	Let $V=(v^{(m)})_{m\in\mathbb N}$ be a decreasing sequence of strictly positive weights, $\phi:\mathbb N\rightarrow \mathbb N$ be a strictly increasing function with $\phi(1)>1$ and $w=(w_j)_{j\in\mathbb N}$ be a sequence of positive numbers. The following assertions are equivalent: \\
	(i) $B_{w,\phi}$ is well-defined on $k_p(V)$; \\
	(ii) $B_{w,\phi}$ is bounded on $k_p(V)$; \\
	(iii) For every $m\in\mathbb N$ there exist $n\in\mathbb N$ and $C>0$ such that $w_{\phi(j)} v_j^{(n)}\leq C v_{\phi(j)}^{(m)}$ holds for every $j\in\mathbb N$.
\end{theorem}
\begin{proof}
	(i)$\Rightarrow$(ii) If $B_{w,\phi}$ is well-defined on $k_p(V)$, then we can easily check that it has closed graph, which implies boundedness of $B_{w,\phi}$ by Closed Graph Theorem.
	
	(ii)$\Rightarrow$(iii) Assume that $B_{w,\phi}$ is bounded on $k_p(V)$. By Grothendieck's Factorization Theorem, for every $m\in\mathbb N$ there exists $n\in\mathbb N$ such that $B_{w,\phi}:l_p(v^{(m)})\rightarrow l_p(v^{(n)})$ is well-defined and continuous.  Therefore there exists $C>0$ such that
	\[ \| w_{\phi(j)} e_j \|_{l_p(v^{(n)})} \leq C \| e_{\phi(j)} \|_{l_p(v^{(m)})} \]
	holds for every $j\in\mathbb N$. This yields $w_{\phi(j)} v_j^{(n)}\leq Cv^{(m)}_{\phi(j)}$.
	
	(iii)$\Rightarrow$(i) In order to show that $B_{w,\phi}$ is well-defined on $k_p(V)$, let $x=(x_j)_{j\in\mathbb N}\in k_p(V)$ be arbitrary. For $m\in\mathbb N$ with $x\in l_p(v^{(m)})$, by hypothesis, we can find $n>m$ and $C>0$ such that $w_{\phi(j)} v_j^{(n)}\leq C v_{\phi(j)}^{(m)}$ for every $j\in\mathbb N$. Then we obtain
	\[ \| B_{w,\phi}x \|^p_{l_p(v^{(n)})}=\sum_{j\in\mathbb N}(w_{\phi(j)}x_{\phi(j)} v_j^{(n)})^p\leq \sum_{j\in\mathbb N}(C v_{\phi(j)}^{(m)}x_{\phi(j)})^p \leq C^p \sum_{j\in\mathbb N}(v_j^{(m)}x_j)^p=C^p\|x \|^p_{l_p(v^{(m)})}. \]
	Hence we deduce that $B_{w,\phi}x\in l_p(v^{(n)})$, which concludes the proof.
\end{proof}

For the special case of $\phi(j)=j+1$, the above theorem gives a characterization of bounded weighted backward shift $B_w$, which is formulated by
\[ \forall m\in\mathbb N, \quad \exists n\in\mathbb N, \quad \sup_{j\in\mathbb N} \frac{w_{j+1}v_j^{(n)}}{v_{j+1}^{(m)}}<\infty. \]

The following proposition characterizes $\mathcal F$-transitive weighted backward shifts defined on $k_p(V)$.
\begin{proposition}
	Let $V=(v^{(m)})_{m\in\mathbb N}$ be a decreasing sequence of strictly positive weights and $w=(w_j)_{j\in\mathbb N}$ be a sequence of positive numbers such that the weighted backward shift $B_w$ is continuous on $k_p(V), p\in \{0\}\cup [1,\infty)$. The following assertions are equivalent: \\
	$(i)$ $B_w$ is $\mathcal F-$transitive on $k_p(V)$;  \\
	$(ii)$ $B_w$ is $\widetilde{\mathcal F}-$transitive on $k_p(V)$; \\
	$(iii)$ For every set $I\in\mathcal F^*$ and every $s\in \mathbb Z_+$, there is $m\in\mathbb N$ such that
	\[  \liminf_{I\ni j\rightarrow\infty} (\prod_{l=1}^{s+j}w_l)^{-1}v_{s+j}^{(m)}=0. \]  \\
	Furthermore, if $\mathcal F^*$ is translation invariant, then condition $(iii)$ can be simplified as follows: \\
	$(iii)'$ For every set $I\in \mathcal F^*$, there is $m\in\mathbb N$ such that
	\[  \liminf_{I\ni j\rightarrow\infty} (\prod_{l=1}^{j}w_l)^{-1} v_{j}^{(m)}=0.  \]
\end{proposition}
\begin{proof}
	One can easily check that via the mapping
	\[ S:k_p(V)\rightarrow k_p(A), x=(x_j)_{j\in\mathbb N}\mapsto ((\prod_{l=1}^j w_l)x_j)_{j\in\mathbb N}, \]
	$B_w$ defined on $k_p(V)$ is conjugate to $B$ on $k_p(A)$ where $a^{(m)}_j=\frac{v^{(m)}_j}{\prod_{l=1}^j w_l}$, that is, $B\circ S=S \circ B_w$. Now the conclusion follows by the fact $\| e_j \|_{l_p(a^{(m)})}=a^{(m)}_j$ and Theorem 3.2.
\end{proof}

By using similar conjugacy as in the above proof, we obtain one sufficient condition for $\mathcal F$-transitivity of $B_{w}$, which involves the notion of $\mathcal F-$convergence.
\begin{corollary}
	
	Let $V=(v^{(m)})_{m\in\mathbb N}$ be a decreasing sequence of strictly positive weights, $w=(w_j)_{j\in\mathbb N}$ be a sequence of positive numbers such that the weighted backward shift $B_w$ is continuous on $k_p(V)(p\in \{0\}\cup [1,\infty))$ and $\mathcal F$ be a Furstenberg family such that $\mathcal F^*$ is translation invariant.
	If there exists $m\in\mathbb N$ such that
	\[ \mathcal F-\lim_j \frac{v_j^{(m)}}{\prod_{l=1}^j w_l}=0, \]
	then $B_w$ is $\mathcal F-$transitive on $k_p(V)$.
\end{corollary}
\begin{proof}
	This follows directly from the conjugacy relation and Proposition 3.4.
\end{proof}

For a general case, we obtain the following results regarding strong transitivity properties of weighted pseudo-shifts on K\"{o}the co-echelon spaces. Corollary 4.4 characterizes topological mixing for $B_{w,\phi}$, whereas Corollary 4.5 and 4.6 show a necessary condition and a sufficient one for $\mathcal F-$transitivity, respectively. We omit their proofs since they are direct consequences of Theorem 3.8, Propositions 3.10 and 3.11.

\begin{corollary}
	Let $V=(v^{(m)})_{m\in\mathbb N}$ be a decreasing sequence of strictly positive weights, $\phi:\mathbb N\rightarrow \mathbb N$ be a strictly increasing function with $\phi(1)>1$ and $w=(w_j)_{j\in\mathbb N}$ be a sequence of positive numbers such that $B_{w,\phi}$ is bounded on $k_p(V)$. Then the following assertions are equivalent: \\
	(i) $B_{w,\phi}$ is topologically mixing on $k_p(V)$; \\
	(ii) For every infinite set $I\subset\mathbb N$ and $s\in\mathbb N$ there exists $m\in\mathbb N$ such that
	\[
	\liminf_{I\ni j\rightarrow \infty}\Big( \prod_{l=1}^{j}w_{\phi^l(s)} \Big)^{-1}v_{\phi^j(s)}^{(m)}=0.
	\]
\end{corollary}

\begin{corollary}
	Let $V=(v^{(m)})_{m\in\mathbb N}$ be a decreasing sequence of strictly positive weights, $\phi:\mathbb N\rightarrow \mathbb N$ be a strictly increasing function with $\phi(1)>1$ and $w=(w_j)_{j\in\mathbb N}$ be a sequence of positive numbers such that $B_{w,\phi}$ is bounded on $k_p(V)$ and $\mathcal F$ be a Furstenberg family. If $B_{w,\phi}$ is $\mathcal F-$transitive on $k_p(V)$, then we have the following: \\
	For every set $I\subset \mathcal F^*$ and $s\in\mathbb N$ there exists $m\in\mathbb N$ such that \[
	\liminf_{I\ni j\rightarrow \infty}\Big( \prod_{l=1}^{j}w_{\phi^l(s)} \Big)^{-1}v_{\phi^j(s)}^{(m)}=0.
	\]
	
\end{corollary}

\begin{corollary}
	Let $V=(v^{(m)})_{m\in\mathbb N}$ be a decreasing sequence of strictly positive weights, $\phi:\mathbb N\rightarrow \mathbb N$ be a strictly increasing function with $\phi(1)>1$ and $w=(w_j)_{j\in\mathbb N}$ be a sequence of positive numbers such that $B_{w,\phi}$ is bounded on $k_p(V)$ and $\mathcal F$ be a Furstenberg family. If for every set $I\subset \mathcal F^*$ and $s\in\mathbb N$ there exists $m\in\mathbb N$ such that
	\[
	\liminf_{I\ni j\rightarrow \infty}\Big( \prod_{l=1}^{j}w_{\phi^l(r)} \Big)^{-1}v_{\phi^j(r)}^{(m)}=0.
	\]
	holds for every $1\leq r\leq s$, then $B_{w,\phi}$ is $\mathcal F-$transitive on $k_p(V)$.
\end{corollary}

\section{Applications}

\subsection{Weighted pseudo-shifts on duals of power series spaces}
In this subsection we apply the results obtained in Section 3 to weighted pseudo-shifts defined on duals of power series spaces. Let $(\alpha_j)_{j\in\mathbb N}$ be an increasing sequence of positive numbers with $\lim_{j\rightarrow\infty}\alpha_j=\infty$. If we set $a^{(m)}_j=e^{m\alpha_j}$, then we have a certain sequence space

\[ \Lambda_{\infty}(\alpha):=\lambda_2((a^{(m)})_{m\in\mathbb N})=\{ x\in\mathbb K^\mathbb N :\forall m\in\mathbb N, \| x \|_m^2:=\sum_{j=1}^\infty |x_j|^2 e^{2m\alpha_j}<\infty\}, \]
which is called a \emph{power series space of infinite type}. Analogously, by setting $b^{(m)}_j=e^{-\frac{\alpha_j}{m}}$ we obtain
\[ \Lambda_0(\alpha):=\lambda_2((b^{(m)})_{m\in\mathbb N})=\{ x\in\mathbb K^\mathbb N:\forall m\in\mathbb N, \| x \|_m^2=\sum_{j=1}^\infty |x_j|^2 e^{-\frac{2\alpha_j}{m}} <\infty\}, \]
that is, the \emph{power series space of finite type}. One can check that the duals of the above spaces are given by $\Lambda_\infty'(\alpha)=k_2((e^{-m\alpha_j})_{m,j\in\mathbb N})$ and $\Lambda_0(\alpha)=k_2((e^{\frac{\alpha_j}{m}})_{m,j\in\mathbb N})$. Now we study weighted pseudo-shifts defined on these spaces.

\begin{corollary}
	Let $(\alpha_j)_{j\in\mathbb N}$ be an increasing sequence of positive numbers with $\lim_{j\rightarrow\infty}\alpha_j=\infty$, $\phi:\mathbb N\rightarrow \mathbb N$ be a strictly increasing function with $\phi(1)>1$ and $w=(w_j)_{j\in\mathbb N}$ be a sequence of positive numbers. Then we have the following:
	
	(a) The following assertions are equivalent:
	
	\quad (i) $B_{w,\phi}$ is well-defined on $\Lambda'_\infty(\alpha)$;
	
	\quad (ii) $B_{w,\phi}$ is continuous on $\Lambda'_\infty(\alpha)$;
	
	\quad (iii) For every $m\in\mathbb N$, there exists $n\in\mathbb N$ such that
	\[ \sup_{j\in\mathbb N}(\log w_{\phi(j)}+m\alpha_{\phi(j)}-n\alpha_{j})<\infty. \]
	
	(b) The following assertions are equivalent:
	
	\quad (i) $B_{w,\phi}$ is well-defined on $\Lambda'_0(\alpha)$;
	
	\quad (ii) $B_{w,\phi}$ is continuous on $\Lambda'_0(\alpha)$;
	
	\quad (iii) For every $m\in\mathbb N$, there exists $n\in\mathbb N$ such that
	\[ \sup_{j\in\mathbb N}(\log w_{\phi(j)}+\frac{\alpha_j}{n}-\frac{\alpha_{\phi(j)}}{m})<\infty. \]
\end{corollary}
\begin{proof}
	We only prove in the case of $\Lambda'_\infty(\alpha)$. Since the weights are given by $v^{(m)}_j=e^{-m\alpha_j}$, $B_{w,\phi}$ is well-defined(and continuous) if and only if
	\[ \forall m\in\mathbb N, \quad \exists n\in\mathbb N, \quad \exists C>0,\quad \forall j\in\mathbb N, \quad w_{\phi(j)}e^{-n\alpha_j}\leq Ce^{-m\alpha_{\phi(j)}} \]
	by Theorem 4.1. Now by taking logarithm on each side, we obtain (iii).
\end{proof}
\begin{corollary}
	Let $(\alpha_j)_{j\in\mathbb N}$ be an increasing sequence of positive numbers with $\lim_{j\rightarrow\infty}\alpha_j=\infty$ and $w=(w_j)_{j\in\mathbb N}$ be a sequence of positive numbers as above such that $B_w$ is well-defined(and hence continuous) on $\Lambda'_\infty(\alpha)$ or $\Lambda'_0(\alpha)$, respectively. If $\mathcal F$ is a translation invariant Furstenberg family, then we have the following:
	
	(a) The following assertions are equivalent:
	
	\quad (i) $B_{w}$ is $\mathcal F-$transitive $\Lambda'_\infty(\alpha)$;
	
	\quad (ii) $B_{w}$ is $\widetilde{\mathcal F}-$transitive on $\Lambda'_\infty(\alpha)$;
	
	\quad (iii) For any set $I\in\mathcal F^*$ there exists $m\in\mathbb N$ such that
	\[ \limsup_{I\ni j\rightarrow\infty}\Big(\sum_{l=1}^j \log w_l +m\alpha_j\Big)=+\infty. \]
	
	(a) The following assertions are equivalent:
	
	\quad (i) $B_{w}$ is $\mathcal F-$transitive $\Lambda'_0(\alpha)$;
	
	\quad (ii) $B_{w}$ is $\widetilde{\mathcal F}-$transitive on $\Lambda'_0(\alpha)$;
	
	\quad (iii) For any set $I\in\mathcal F^*$ there exists $m\in\mathbb N$ such that
	\[ \limsup_{I\ni j\rightarrow\infty}\Big(\sum_{l=1}^j \log w_l -\frac{\alpha_j}{m}\Big)=+\infty. \]
\end{corollary}
\begin{proof}
	This is a direct implication Proposition 4.2, where $\phi(j)=j+1$ and $v^{(m)}_j=e^{-m\alpha_j}$ or $v^{(m)}_j=e^{\frac{\alpha_j}{m}}$.
\end{proof}

We can also give a characterization of topologically mixing weighted pseudo-shifts defined on duals of power series spaces by using Corollary 4.4. In order to avoid redundancy, we do not write it here.
\subsection{Differentiation operator on the space of germs of holomorphic functions}

Many natural spaces arising in analysis are isomorphic to power series spaces and its duals. For instance, the space of entire functions $\mathcal H(\mathbb C)$ and the space of rapidly decreasing functions $\mathcal S(\mathbb R)$ are isomorphic to power series spaces of infinite type, whereas the space $\mathcal H(\mathbb D)$ is isomorphic to $\Lambda_0((j)_{j\in\mathbb N})$. The dual of $\mathcal H(\mathbb C)$ and $\mathcal H(\mathbb D)$ are $H(\{0\})$ and $H(\mathbb D)$, respectively, that is, the space of germs of holomorphic functions in the origin and the unit disc. Here we study the dynamics of the differentiation operator
\[D:H(G)\rightarrow H(G), \sum_j a_j z^j\mapsto \sum_j ja_j z^{j-1}\]
where $G=\mathbb D$ or $G=\{0 \}$. It is straightforward to check that $D$ is isomorphic to a weighted backward shift $B_{(j)_{j\in\mathbb N}}$ on $\Lambda'_\infty((j)_{j\in\mathbb N})$(for $G=\mathbb \{0\}$) or $\Lambda_0'((j)_{j\in\mathbb N})$(for $G=\mathbb D$). By applying the discussions in above sections, it is possible to investigate the dynamical behavior of this operator.

\begin{theorem}
	Let $G=\{0\}$ or $\mathbb D$, $H(G)$ be the space of germs of holomorphic functions in $G$ and $D:H(G)\rightarrow H(G)$ be a differentiation operator. Then $D$ is Devaney chaotic, topologically mixing and frequently hypercyclic on $H(G)$.
\end{theorem}
\begin{proof}
	We first consider the case $G=\mathbb D$. It suffices to show that $B_w$ possesses the mentioned properties on $\Lambda_0'((j)_{j\in\mathbb N})$ where $w_j=j$. To this end, we use Proposition 4.2. Clearly the sequence $(\frac{e^j}{j!})_{j\in\mathbb N}$ converges to 0 and condition (iii)$'$ of Proposition 4.2 is satisfied for $\mathcal F=\mathcal F_{\textrm{cof}}$ and $m=1$. Furthermore, we can check that this sequence even belongs to $l_2$ and thus $B_w$ is Devaney chaotic on $\Lambda_0'((j)_{j\in\mathbb N})$ by Corollary 3.7, e) \cite{BK20}. Since $B_w$ is Devaney chaotic, it is frequently hypercyclic by Proposition 3.7.
	
	A similar discussion verifies that $D$ is Devaney chaotic, topologically mixing and frequently hypercyclic on $H(\{0\})$.
\end{proof}


\begin{thebibliography}{99}

\bibitem{AK21}
\newblock M. Amouch, N. Karim,
\newblock Strong transitivity of composition operators,
\newblock Acta Math. Hungar. (2021) https://doi.org/10.1007/s10474-021-01140-y.

\bibitem{BG06}
\newblock F. Bayart, S. Grivaux,
\newblock Frequently hypercyclic operators,
\newblock Trans. Amer. Math. Soc. (2006) 5083-5117.


\bibitem{BG18}
\newblock A. Bonilla. K. -G. Grosse-Erdmann,
\newblock Upper frequent hypercyclicity and related notions,
\newblock Rev. Mat. Complut. (2018) 673-711.

\bibitem{BG22}
\newblock A. Bonilla, K. -G. Grosse-Erdmann, A. Mart\'{\i}nez, A. Peris,
\newblock Frequently recurrent operators,
\newblock J. Funct. Anal. (2022) no.109713.

\bibitem{BK20}
\newblock J. Bonet, T. Kalmes, A. Peris,
\newblock Dynamics of shift operators on non-metrizable sequence spaces,
\newblock Rev. Mat. Iberoam., (2021) 2373-2397.

\bibitem{BM09}
\newblock F. Bayart, \'{E}. Matheron,
\newblock Dynamics of Linear Operators,
\newblock Cambridge Tracts in Math., 179, Cambridge University Press, Cambridge, 2009.

\bibitem{BM16}
\newblock J. B\`{e}s, Q. Menet, A. Peris, Y. Puig,
\newblock Recurrence properties of hypercyclic operators,
\newblock Math. Ann. (2016) 545-572.

\bibitem{BM19}
\newblock J. B\`{e}s, Q. Menet, A. Peris, Y. Puig,
\newblock Strong transitivity properties for operators,
\newblock J. Differ. Equations (2019) 1313-1337.

\bibitem{BM95}
\newblock L. Bernal-Gonz\'{a}lez, A. Montes-Rodr\'{\i}guez,
\newblock Universal functions for composition operators,
\newblock Complex Variables Theory Appl. (1995) 47-56.

\bibitem{BR15}
\newblock F. Bayart, I. Z. Ruzsa,
\newblock Difference sets and frequently hypercyclic weighted shifts,
\newblock Ergod. Theor. Dyn. Syst. (2015) 691-709.

\bibitem{CM14}
\newblock G. Costakis, A. Manoussos, I. Parissis,
\newblock Recurrent linear operators,
\newblock Complex Anal. Oper. Th. (2014) 1601-1643.

\bibitem{D86}
\newblock L. R. Devaney,
\newblock An introduction to chaotic dynamical systems,
\newblock Benjamin/Cummings, Menlo Park, CA, 1986; second edition, Addison-Wesley, Redwood City, CA, 1989.

\bibitem{F81}
\newblock H. Furstenberg,
\newblock Recurrence in Ergodic Theory and Combinatorial Number Theory,
\newblock Princeton University Press, Princeton, NJ, 1981.

\bibitem{G00}
\newblock K. -G. Grosse-Erdmann,
\newblock Hypercyclic and chaotic weighted shifts,
\newblock Stud. Math. (2000) 47-68.

\bibitem{GP11}
\newblock K. -G. Grosse-Erdmann, A. Peris,
\newblock Linear chaos,
\newblock Universitext, Springer, London, 2011.

\bibitem{JC25}
\newblock H. Ju, J. Choe,
\newblock $J^\mathcal F-$class weighted composition operators,
\newblock Pure Appl. Math. Q. (2025) 2005-2033.

\bibitem{L24}
\newblock J. Li,
\newblock Trichotomy for the orbits of a hypercyclic operator on a Banach space,
\newblock Proc. Amer. Math. Soc. (2024) 5207-5217.

\bibitem{LQ23}
\newblock R. Liang, P. Qin, Y. Shu,
\newblock Unbounded chaotic weighted pseudo-shift,
\newblock arXiv:2303.06829v2 [math.FA] 10 May 2023.

\bibitem{M17}
\newblock Q. Menet,
\newblock Linear chaos and frequent hypercyclicity,
\newblock Trans. Amer. Math. Soc. (2017) 4977-4994.

\bibitem{MV97}
\newblock R. Meise, D. Vogt,
\newblock Introduction to functional analysis,
\newblock  Oxford Graduate Texts
in Mathematics, volume 2, The Clarendon Press Oxford University Press, New York, 1997.

\bibitem{P18}
\newblock A. Peris,
\newblock A hypercyclicity criterion for non-metrizable topological vector spaces,
\newblock arXiv:1804.04884v1 [math.FA] 13 Apr 2018.

\bibitem{S10}
\newblock S. Shkarin,
\newblock Remarks on common hypercyclic vectors,
\newblock J. Funct. Anal. (2010) 132-160.

\bibitem{S95}
\newblock H. N. Salas,
\newblock Hypercyclic weighted shifts,
\newblock Trans. Amer. Math. Soc. (1995) 993-1004.

\bibitem{WZ13}
\newblock X. Wu, P. Zhu,
\newblock Li-Yorke chaos of backward shift operators on K\"{o}the sequence spaces,
\newblock Topol. Appl. (2013) 924-929.

\bibitem{WZ17}
\newblock Y. Wang, Z. Zhou,
\newblock Disjoint hypercyclic powers of weighted pseudo-shifts,
\newblock Bull. Malays. Math. Sci. Soc. (2017) 1-20.


\bibitem{YY17}
\newblock Z. Yin, Q. Yang,
\newblock Distributionally $n$-scrambled set for weighted shift operators,
\newblock J. Dyn. Control Syst. (2017) 693-708.

\end{thebibliography}
\end{document}